\documentclass[11pt,a4paper,reqno]{amsart}
\usepackage{amssymb,mathtools,geometry,microtype}
\usepackage[hidelinks]{hyperref}
\hypersetup{pdfauthor={Senping Luo and Boyi Shi},pdftitle={Convergence of minimizers from the Yukawa liquid drop model to Gamow liquid drop model}}
\numberwithin{equation}{section}
\newtheorem{theorem}{Theorem}[section]
\newtheorem{corollary}[theorem]{Corollary}
\newtheorem{lemma}[theorem]{Lemma}
\newtheorem{proposition}[theorem]{Proposition}
\DeclareMathOperator*{\argmin}{arg\,min}
\makeatletter
\renewcommand{\@settitle}{\begin{center}\normalfont\Large\bfseries
  \setlength{\baselineskip}{23pt}\@title\par\end{center}}
\makeatother
\title[Yukawa and Gamow liquid drops in three dimensions]{\makebox[\linewidth][c]{Convergence of minimizers from the Yukawa liquid drop model}\\ to Gamow liquid drop model}
\author[Senping Luo]{Senping Luo}
\address[S. Luo]{School of Mathematics and Statistics, Jiangxi Normal University, Nanchang 330022, China}
\email[S. Luo]{luosp1989@163.com}
\author[Boyi Shi]{Boyi Shi}
\address[B. Shi]{School of Mathematics and Statistics, Jiangxi Normal University, Nanchang 330022, China}
\email[B. Shi]{sby1121656811@163.com}
\date{}
\begin{document}
\begin{abstract}
We classify the classical and generalized minimizers of the three-dimensional Yukawa liquid drop model for all volumes $V>0$ and screening rates $0<\alpha\le\alpha_0=0.152150158787096\ldots$.
A classical minimizer exists if and only if $V\le V_*(\alpha)$ and is then a ball, unique up to translation.
Every generalized minimizer consists of equal balls. We determine the transition volumes $V_n(\alpha)$ between $n$ and $n+1$ balls and prove that each increases strictly with $\alpha$.
As $\alpha\downarrow0$, we recover the theorem of Chodosh and Gianocca on classical minimizers and classify all generalized minimizers of Gamow's model.
At $V=V_n(0)$, both families minimize Gamow's energy. Weak screening selects the family with $n$ balls, lowering its energy relative to that of $n+1$ balls by $\alpha V^2/[n(n+1)]+O(\alpha^2)$.
\end{abstract}
\maketitle

\section{Classification at every volume}
We model a drop in three-dimensional physical space by a set $E\subset\mathbb R^3$ of finite perimeter and prescribed volume $|E|=V>0$. Its energy is
\begin{equation}\label{eq:1.1}
 F_\alpha(E)=P(E)+D_\alpha(E),\qquad
 D_\alpha(E)=\iint_{E\times E}\frac{e^{-\alpha|x-y|}}{|x-y|}\,dx\,dy .
\end{equation}
For a smooth drop, $P(E)$ is its surface area. The interaction term $D_\alpha(E)$ is driven by the Yukawa potential and is the repulsive self-energy of a uniform charge distribution in $E$, with inverse screening length $\alpha\ge0$. At zero screening the kernel reduces to the three-dimensional Coulomb potential $1/|x-y|$, and we recover the liquid drop energy $F_0(E)$ of Gamow~\cite{Gamow30}. We denote by $B[V]$ the centered ball of volume $V$, with radius $R(V)=(3V/(4\pi))^{1/3}$, and write
\[
 b_\alpha(V)=F_\alpha(B[V]),\qquad e_\alpha(V)=\inf_{|E|=V}F_\alpha(E).
\]
A classical minimizer attains $e_\alpha(V)$. Following Kn\"upfer, Muratov and Novaga~\cite{KMN}, we call a finite or countable family $E=(E_i)$, $|E_i|>0$, a generalized minimizer if
\[
 \sum_i |E_i|=V,\qquad F_\alpha(E):=\sum_i F_\alpha(E_i)=e_\alpha(V).
\]
We identify sets up to null sets and families up to independent translations and permutation.
By Novaga and Pratelli~\cite[Proposition~1.2]{r6}, generalized minimizers exist for every $V>0$, and each component satisfies $F_\alpha(E_i)=e_\alpha(|E_i|)$ (see also~\cite{r2}). Novaga and Onoue~\cite{NO} proved the corresponding existence result for the fractional perimeter and repulsive kernels that decay at infinity.

For the Coulomb interaction in dimension three, Kn\"upfer and Muratov~\cite{KMgeneral} proved uniqueness of the ball at small volumes. For Riesz interactions, Frank and Nam~\cite{FN} proved existence up to the volume at which one ball and two equal balls at infinite separation have the same energy. Chodosh and Gianocca~\cite[Theorem~1.1]{r3} classified the classical Gamow minimizers. With their Coulomb term $\tfrac12D_0(E)$, the critical volume is $2V_*(0)$ in the notation of \eqref{eq:volumes-zero}.

Kn\"upfer, Muratov and Novaga~\cite{KMN} asked how screening changes the shape of minimizing droplets. In the periodic three-dimensional Ohta--Kawasaki model, they identified the threshold for droplet formation in terms of the minimum Gamow energy per unit volume~\cite{KMNonset}.

Bronsard, DeMason and Topaloglu~\cite[Theorems~1.2 and~1.3]{r1} proved existence for every $\alpha\ge0$ and $0<V<V_*(0)$. They also proved that the ball uniquely minimizes up to translation for sufficiently small volumes, uniformly in $\alpha$. For $\alpha\ge(2\pi)^{1/3}$, the existence theorem of Cheng, Daneri and Runa~\cite[Theorem~1]{CDR26} applies at every volume.

Bronsard, Merlet and Pegon~\cite[Section~4.3, Lemma~4.6]{r2} showed that for $\alpha=25/14$ there is a volume at which a connected Yukawa minimizer exists and no ball minimizes. Their proof uses the screening length $\kappa=0.56$, so that $\alpha=1/\kappa$. They further conjectured that for suitable parameters minimizers exist and none is radial~\cite[Conjecture~D]{r2}.

In previous work with Wei, the first author determined the planar transition volumes $(3\pi/4)\sqrt{n(n+1)}$ for $P(E)+\tfrac12 D_0(E)$~\cite{LWplanar} and the critical volume for ball minimizers of Riesz and Yukawa atomic energies~\cite{LWatomic}. For planar conducting drops, Muratov, Novaga and Ruffini~\cite[Theorem~2.4]{MNR} proved that the disk uniquely minimizes up to translation for $\lambda\le4|E|/\pi$ and that the infimum is unattained above this threshold. For conducting Riesz drops in $d\ge3$ with the volume of a ball of radius $R$, we proved that this ball minimizes precisely for $0<\lambda\le 2\pi^{(d-1)/2}R^{2d-2}/\Gamma((d+1)/2)$~\cite{LSconducting}. We determine how screening shifts the three-dimensional Gamow transition volumes.

At the endpoint $\alpha=\alpha_0$, the first transition volume satisfies
\[
 V_*(\alpha_0)\left[7+\bigl(1+2\alpha_0R(V_*(\alpha_0))\bigr)
              e^{-2\alpha_0R(V_*(\alpha_0))}\right]=16.
\]

\begin{theorem}[Classical and generalized minimizers in three dimensions]\label{thm:1.1}
Let $V>0$ and $0<\alpha\le\alpha_0$, where $\alpha_0=0.152150158787096\ldots$ is given by \eqref{eq:screening-endpoint}. In particular, the conclusions hold for $0<\alpha\le\frac16\sqrt{5/6}$.

\smallskip\noindent\textup{(i)} \textbf{Classical minimizers.}
Let $V_*(\alpha)$ be the unique positive solution of $b_\alpha(V)=2b_\alpha(V/2)$. Then
\begin{equation}\label{eq:1.2}
 \argmin_{|E|=V} F_\alpha(E)=
 \begin{cases}
 \{B[V]+x:x\in\mathbb R^3\}, & 0<V\le V_*(\alpha),\\
 \varnothing, & V>V_*(\alpha).
 \end{cases}
\end{equation}

\smallskip\noindent\textup{(ii)} \textbf{Generalized minimizers.}
The energy per unit volume of a ball of volume $v$ is $F_\alpha(B[v])/v$. It is smallest at the unique positive solution $v=v_\alpha$ of
\[
 6v\int_0^1 t^2(1-t^2)\exp\!\left(-\alpha t\sqrt[3]{6v/\pi}\right)\,dt=1 .
\]
Set $V_0(\alpha)=0$ for $\alpha\ge0$. For each $n\ge1$, the unique transition volume satisfies
\[
 V_n(\alpha)\in(nv_\alpha,(n+1)v_\alpha),\qquad
 n b_\alpha\!\left(\frac{V_n(\alpha)}{n}\right)=(n+1)b_\alpha\!\left(\frac{V_n(\alpha)}{n+1}\right).
\]
The minimizing families are
\begin{equation}\label{eq:1.3}
 \argmin_{\substack{E=(E_i)\\ \sum_i |E_i|=V}} F_\alpha(E)=
 \begin{cases}
 \bigl\{(B[V/n])_{i=1}^{n}\bigr\}, & V_{n-1}(\alpha)<V<V_n(\alpha),\\[3pt]
 \bigl\{(B[V/n])_{i=1}^{n},\ (B[V/(n+1)])_{i=1}^{n+1}\bigr\}, & V=V_n(\alpha).
 \end{cases}
\end{equation}
Thus $e_\alpha(V)=n b_\alpha(V/n)$ for $V_{n-1}(\alpha)<V\le V_n(\alpha)$. At $V=V_*(\alpha)$, one ball and two equal balls both minimize.

\smallskip\noindent\textbf{The transition volumes.}
For every $n\ge1$, $V_n(\alpha)$ is the unique positive volume $V$ satisfying
\begin{equation}\label{eq:volume-equation}
 6V\int_{(n+1)^{-1/3}}^{n^{-1/3}}\!\int_0^1
 u\,t^2(1-t^2)\exp\!\left(-\alpha ut\sqrt[3]{6V/\pi}\right)\,dt\,du
 =\sqrt[3]{n+1}-\sqrt[3]{n}.
\end{equation}
The case $n=1$ gives $V_*(\alpha)$. We give an equivalent equation in elementary functions in \eqref{eq:mf-inverse} and a convergent series for $V_*(\alpha)$ in \eqref{eq:mf-direct}.
For each $n\ge1$, $V_n(\alpha)$ is real analytic and strictly increasing in $\alpha$, with
\begin{equation}\label{eq:volumes-zero}
 V_n(0)=\frac{5[n(n+1)]^{2/3}}{2\bigl(\sqrt[3]{n}+\sqrt[3]{n+1}\bigr)},\qquad
 V_*(0)=\frac{5\sqrt[3]{4}}{2(1+\sqrt[3]{2})}.
\end{equation}
As $\alpha\downarrow0$,
\begin{equation}\label{eq:star-asymptotic}
 \begin{aligned}
 V_*(\alpha)=V_*(0)
 &+(1.479865932089\ldots)\,\alpha+(0.975722242250\ldots)\,\alpha^2\\
 &+(0.591959699045\ldots)\,\alpha^3+O(\alpha^4).
 \end{aligned}
\end{equation}
\end{theorem}

\newpage
\begin{corollary}[From Yukawa to Gamow in dimension three]\label{cor:gamow-limit}
\leavevmode\par\smallskip\noindent\textup{(i)} \textbf{Classical minimizers.}
As $\alpha\downarrow0$, we recover the theorem of Chodosh and Gianocca~\cite[Theorem~1.1]{r3}.
For $0<V\le V_*(0)$, the ball $B[V]$ uniquely minimizes $F_0$ and every $F_\alpha$ with $0<\alpha\le\alpha_0$, up to translation. For each fixed $V>V_*(0)$, the infimum $e_0(V)$ is unattained, as is $e_\alpha(V)$ for all sufficiently small $\alpha>0$.

\smallskip\noindent\textup{(ii)} \textbf{Generalized minimizers.}
We obtain a new classification of generalized Gamow minimizers with explicit transition volumes \eqref{eq:volumes-zero}. For each $n\ge1$,
\[
 \argmin_{\substack{E=(E_i)\\ \sum_i|E_i|=V}} F_0(E)=
 \begin{cases}
 \bigl\{(B[V/n])_{i=1}^{n}\bigr\},& V_{n-1}(0)<V<V_n(0),\\[3pt]
 \bigl\{(B[V/n])_{i=1}^{n},\ (B[V/(n+1)])_{i=1}^{n+1}\bigr\},& V=V_n(0).
 \end{cases}
\]

\smallskip\noindent\textup{(iii)} \textbf{Selection by screening.}
As $\alpha\downarrow0$, $V_n(\alpha)\downarrow V_n(0)$. For each fixed $V_{n-1}(0)<V\le V_n(0)$ and all sufficiently small $\alpha>0$, the unique generalized Yukawa minimizer consists of $n$ balls of volume $V/n$, and
\[
 e_\alpha(V)=e_0(V)-\frac{V^2}{n}\alpha+O_V(\alpha^2).
\]
In particular, at $V=V_n(0)$ screening selects the family with fewer balls.
If $\alpha_j\downarrow0$ and $V^{(j)}\to V>0$, generalized Yukawa minimizers converge along a subsequence, componentwise in $L^1$ up to translations and permutation, to a generalized Gamow minimizer of volume $V$.

For $0<\alpha\le\alpha_0$, the energy difference per unit volume attains its maximum only at $V=V_*(0)$.
\begin{equation}\label{eq:limit}
 \begin{aligned}
 \max_{V>0}\frac{e_0(V)-e_\alpha(V)}{V}
 &=\frac{b_0(V_*(0))-b_\alpha(V_*(0))}{V_*(0)}\\
 &=V_*(0)\alpha-\frac{18}{35}V_*(0)\left(\frac{3V_*(0)}{4\pi}\right)^{1/3}
 \alpha^2+O(\alpha^3).
 \end{aligned}
\end{equation}
\end{corollary}

By the theorem of Chodosh and Gianocca~\cite{r3}, each component of a generalized Gamow minimizer is a ball. Frank and Lieb~\cite[Proposition~4.3 and Lemma~4.4]{FL} reduced the Coulomb problem for spherical partitions to the choice of the number of equal balls. Formula~\eqref{eq:volumes-zero} gives all the transition volumes explicitly.

In their study of diblock copolymers at small volume fraction, Choksi and Peletier~\cite[Section~7, p.~1367]{CP10} conjectured that all positive masses in an admissible partition for the three-dimensional second-order limit are equal. Alama, Bronsard, Choksi and Topaloglu~\cite[discussion following Theorem~5]{ABCT} obtained generalized Gamow minimizers by letting an attractive background potential vanish and conjectured equipartition of mass among the components of every generalized minimizer. Corollary~\ref{cor:gamow-limit}\textup{(ii)} confirms both predictions for the three-dimensional Coulomb interaction. The local problem of Choksi and Peletier~\cite[Section~4]{CP10} has kernel $1/(4\pi|x-y|)$. The dilation $E\mapsto(4\pi)^{1/3}E$ therefore gives the transition masses $4\pi V_n(0)$ in their normalization.

At $V=V_*(0)$, Gao and Zhang~\cite[Proposition~4.2]{GZC26} proved that every minimizing sequence for $F_0$ has a subsequence asymptotic in measure to either a single ball or a pair of equal balls whose separation tends to infinity. For Riesz exponents close to one, they classified the limiting profiles for volumes up to $3/2$ times the first transition volume~\cite[Theorem~5.3]{GZR26}. Corollary~\ref{cor:gamow-limit}\textup{(iii)} identifies the family selected by weak screening at each Coulomb transition.

In Section~2 we derive the transition volumes and prove Corollary~\ref{cor:gamow-limit}. In Sections~3 and~4 we exclude large classical minimizers and prove spherical rigidity. In Section~5 we determine whether the ball remains a local minimizer at the stability threshold.

\newpage
\section{Optimal droplet volumes and the Coulomb limit}
In this section, we compare partitions into balls and determine the volumes at which the minimizing count changes. We then use these thresholds to prove convergence of the minimizing families and their energies in the Gamow limit.

For $\alpha>0$, the dilation $E\mapsto\alpha E$ gives $\alpha^5 F_\alpha(E)=\alpha^3P(\alpha E)+D_1(\alpha E)$. By the ball overlap formula~\cite[Lemma~4.2]{r2}, a ball of radius $r$ in the scaled variables has energy
\begin{equation}\label{eq:2.1}
 \alpha^5 b_\alpha\!\left(\frac{4\pi r^3}{3\alpha^3}\right)
 =\frac{16\pi^2r^3}{3}+8\pi^2\left[1-\left(1-\frac{\alpha^3}{2\pi}\right)r^2-(1+r)^2 e^{-2r}\right].
\end{equation}

\begin{lemma}\label{lem:2.1}
For every $\alpha>0$, the positive component volumes in an optimal spherical partition are equal.
\end{lemma}
\begin{proof}
Suppose two balls of scaled radii $x<y$ are stationary under volume exchange. Differentiating \eqref{eq:2.1} with respect to the scaled volume $4\pi r^3/3$, we obtain
\[
 \frac{(1+x)e^{-2x}-1+\alpha^3/(2\pi)}{x}
 =\frac{(1+y)e^{-2y}-1+\alpha^3/(2\pi)}{y}
 =\frac{(1+y)e^{-2y}-(1+x)e^{-2x}}{y-x}.
\]
Since $\frac{d^2}{ds^2}[(1+s)e^{-2s}]=4se^{-2s}$, integration by parts gives the second derivative of the scaled energy under this exchange as
\[
 \frac{4}{y-x}\int_x^y\left(\frac{s-x}{y^3}-\frac{y-s}{x^3}\right)s e^{-2s}\,ds<0.
\]
Indeed,
\[
 \frac{\int_x^y(s-x)s e^{-2s}\,ds}{\int_x^y(y-s)s e^{-2s}\,ds}
 \leq\frac{\int_x^y(s-x)s\,ds}{\int_x^y(y-s)s\,ds}
 =\frac{x+2y}{2x+y}<\frac{y^3}{x^3}.
\]
The decreasing weight $e^{-2s}$ lowers the mean of $s$ with respect to $s\,ds$ and thus lowers the ratio. Thus no optimal partition contains two unequal balls.

For a fixed number of balls we minimize over the closed volume simplex, since $b_\alpha(0)=0$. We approximate a countable partition by replacing its tail with one ball of the same total volume. The energy of this ball tends to zero. Since
\[
 n b_\alpha(V/n)\ge (36\pi)^{1/3}V^{2/3}n^{1/3}\longrightarrow\infty,
\]
the minimum is attained at a finite $n$.
\end{proof}

Bronsard, Merlet and Pegon~\cite[Proposition~4.4]{r2} determined the optimal energy per unit volume among Yukawa balls. For $q_\alpha(v)=b_\alpha(v)/v$, we integrate the ball overlap to obtain
\begin{equation}\label{eq:2.2}
 \frac{r^2}{3}\frac{d}{dr}q_\alpha(4\pi r^3/3)
 =-1+\pi\int_0^{2r}s^2e^{-\alpha s}\left(1-\frac{s^2}{4r^2}\right)ds .
\end{equation}
The right-hand side increases strictly from $-1$ to $2\pi/\alpha^3-1>0$ for $0<\alpha\le0.1522$. Thus $q_\alpha'(v)<0$ for $0<v<v_\alpha$ and $q_\alpha'(v)>0$ for $v>v_\alpha$. At the zero of the derivative, we substitute $s=2rt$ to obtain the equation in Theorem~\ref{thm:1.1}(ii). For $nv_\alpha<V<(n+1)v_\alpha$,
\[
 \min_{k\ge1}q_\alpha(V/k)=\min\{q_\alpha(V/n),q_\alpha(V/(n+1))\}.
\]
The first term increases with $V$ and the second decreases. Their difference is negative at the left endpoint and positive at the right. Since both arguments lie on the same side of $v_\alpha$ outside this interval, strict monotonicity rules out any other crossing. We denote the unique crossing by $V_n(\alpha)$. At $V=nv_\alpha$ only $n$ minimizes, and for $V\le v_\alpha$ only one ball minimizes.

For $\alpha=0$ we have
\[
 q_0(v)=(36\pi)^{1/3}\left(v^{-1/3}+\tfrac25v^{2/3}\right),\qquad
 \argmin_{v>0}q_0(v)=\{5/4\}.
\]
We recall the equal-volume argument for Coulomb balls~\cite[Proposition~4.3 and Lemma~4.4]{FL}, in a form we shall also use in Section~4. Since $b_0(v)>2b_0(v/2)$ for $v>V_*(0)$, every component of an optimal spherical partition has volume at most $V_*(0)<2$. If two unequal component volumes $x<y$ were optimal, we would have $b_0'(x)=b_0'(y)$. Since $b_0^{(4)}(v)=(36\pi)^{1/3}(16v-56)/(81v^{10/3})<0$ for $0<v\le2$,
\[
 \frac{b_0''(x)+b_0''(y)}{2}<\frac{b_0'(y)-b_0'(x)}{y-x}=0,
\]
contrary to minimality under volume exchange. Thus all the balls have equal volume. Comparing adjacent counts on $5n/4<V<5(n+1)/4$ as above gives precisely the alternatives in \eqref{eq:1.3} at $\alpha=0$ among spherical partitions.

\begin{lemma}[Dependence of the fission volumes on screening]\label{lem:2.2}
The adjacent-count crossings are real analytic and strictly increasing on $0\le\alpha\le0.1522$. Their values and derivatives at zero are
\[
 V_n(0)=\frac{5((n+1)^{1/3}-n^{1/3})}{2(n^{-2/3}-(n+1)^{-2/3})},\qquad
 V_n'(0)=\frac{5V_n(0)^{4/3}}{2(36\pi)^{1/3}n(n+1)(n^{-2/3}-(n+1)^{-2/3})}.
\]
\end{lemma}
\begin{proof}
Put $H_n(\alpha,V)=V[q_\alpha(V/n)-q_\alpha(V/(n+1))]$. By \eqref{eq:2.2}, $\partial_V H_n(\alpha,V_n(\alpha))>0$. For a ball of radius $R$, we differentiate the normalized ball energy using the overlap formula to obtain
\[
 -\partial_\alpha q_\alpha(|B_R|)=4\pi\int_0^{2R}r^2e^{-\alpha r}
 \left(1-\frac{3r}{4R}+\frac{r^3}{16R^3}\right)dr.
\]
The overlap increases strictly with $R$ for $0<r<2R$, so $\partial_\alpha H_n(\alpha,V)<0$. Scaling to the unit ball gives analyticity near $\alpha=0$ as well. The implicit function theorem yields
\[
 V_n'(\alpha)=-\frac{\partial_\alpha H_n(\alpha,V_n(\alpha))}
                       {\partial_V H_n(\alpha,V_n(\alpha))}>0.
\]
To compute $V_n(0)$ and $V_n'(0)$ we use
\[
 \begin{aligned}
 H_n(0,V)&=(36\pi)^{1/3}V^{2/3}\left[n^{1/3}-(n+1)^{1/3}
             +\tfrac25V(n^{-2/3}-(n+1)^{-2/3})\right],\\
 \partial_\alpha H_n(0,V)&=-V^2/[n(n+1)].
 \end{aligned}
\]
\end{proof}

\subsection*{Exact transition volumes}
We integrate \eqref{eq:2.2} with $r=R(V)u$ and $s=2rt$ to obtain
\[
 q_\alpha(V/n)=q_\alpha(V/(n+1))
 \quad\Longleftrightarrow\quad
 \int_{(n+1)^{-1/3}}^{n^{-1/3}}\!
 \left[-\frac{1}{u^2}+6Vu\int_0^1 t^2(1-t^2)e^{-2\alpha R(V)ut}\,dt\right]du=0.
\]
Integrating $u^{-2}$ gives \eqref{eq:volume-equation}. At $\alpha=0$, $\int_0^1t^2(1-t^2)\,dt=2/15$ yields \eqref{eq:volumes-zero}. For $0<\alpha\le0.1522$, we can also recover $V_n(\alpha)$ by inverting a scalar equation in elementary functions. From the energies of $n$ and $n+1$ equal balls in \eqref{eq:2.1}, we obtain
\begin{equation}\label{eq:mf-inverse}
 \begin{aligned}
 V_n(\alpha)&=\frac{4\pi y^3}{3\alpha^3},\\
 \left(1-\frac{\alpha^3}{2\pi}\right)\big((n+1)^{1/3}-n^{1/3}\big)y^2
 &=1+n(1+y/n^{1/3})^2e^{-2y/n^{1/3}}\\
 &\quad -(n+1)\big(1+y/(n+1)^{1/3}\big)^2 e^{-2y/(n+1)^{1/3}} .
 \end{aligned}
\end{equation}
To see uniqueness of the positive solution, we substitute $4\pi y^3/(3\alpha^3)$ for $V$ in $q_\alpha(V/n)=q_\alpha(V/(n+1))$, whose only positive root in $V$ is $V_n(\alpha)$.

\subsection*{Expansion of the first fission volume}
For $0\le\alpha\le0.1522$, we obtain the convergent expansion
\begin{equation}\label{eq:mf-direct}
 \begin{aligned}
 V_*(\alpha)&=V_*(0)\sum_{j=0}^\infty c_j\bigl(2\alpha R(V_*(0))\bigr)^j,\\
 c_j&=\frac{3}{j+3}[t^j]\left(\sum_{i=0}^j
 \frac{30(1-2^{-(i+2)/3})(-t)^i}{(1-2^{-2/3})\,i!(i+2)(i+3)(i+5)}
 \right)^{-(j+3)/3}.
 \end{aligned}
\end{equation}
Here $[t^j]$ extracts the coefficient of $t^j$. For every $N\ge0$,
\[
 \begin{aligned}
 &\left|\frac{V_*(\alpha)}{V_*(0)}
       -\sum_{j=0}^{N}c_j\bigl(2\alpha R(V_*(0))\bigr)^j\right|\\
 &\quad\le\frac{3}{N+4}
 \frac{\bigl(\alpha R(V_*(0))\bigr)^{N+1}
       \exp\!\left(\frac{5(N+4)}{36(1-2^{-2/3})}\right)}
      {1-\alpha R(V_*(0))\exp\!\left(\frac{5}{36(1-2^{-2/3})}\right)}.
 \end{aligned}
\]

We write $s_+=\max\{s,0\}$ and $s_-=\max\{-s,0\}$. By the overlap formula, the crossing condition is $V f(2\alpha R(V))=V_*(0)$, where
\[
 \begin{aligned}
 f(t)&=\int_0^1 e^{-tv}\,d\nu(v),\qquad
 d\nu(v)=\frac{5v\big[(1-v)_+^2(2+v)-(1-2^{1/3}v)_+^2(2+2^{1/3}v)\big]}{1-2^{-2/3}}\,dv,\\
 f(t)&=\frac{30}{1-2^{-2/3}}\sum_{i=0}^{\infty}
 \frac{(-t)^i(1-2^{-(i+2)/3})}{i!(i+2)(i+3)(i+5)} .
 \end{aligned}
\]
Termwise integration gives the series. Moreover,
\[
 \nu\ge0,\qquad \int_0^1 d\nu(v)=1,\qquad
 \int_0^1 v\,d\nu(v)=\frac{5}{24(1-2^{-2/3})}\in(1/2,2/3).
\]
At the first crossing we have
\[
 2\alpha R(V_*(\alpha))\, f\bigl(2\alpha R(V_*(\alpha))\bigr)^{1/3}
 =2\alpha R(V_*(0)).
\]
We apply the Lagrange inversion formula to the cube of the local inverse of
$t\mapsto t f(t)^{1/3}$ at zero. Dividing by $\bigl(2\alpha R(V_*(0))\bigr)^3$ gives \eqref{eq:mf-direct} near zero.

For $|t|\le2$ we take the real part of $e^{i\operatorname{Im}(t)/2}f(t)$ and apply Jensen's inequality. This gives
\[
 \begin{aligned}
 |f(t)|&\ge\cos\bigl(\operatorname{Im}(t)/2\bigr)
  \exp\!\left(-\frac{5|\operatorname{Re}t|}{24(1-2^{-2/3})}\right)\\
 &\ge\frac{4+|\operatorname{Re}t|^2}{8}
  \exp\!\left(-\frac{5|\operatorname{Re}t|}{24(1-2^{-2/3})}\right)
 \ge \exp\!\left(-\frac{5}{12(1-2^{-2/3})}\right),
 \end{aligned}
\]
where we used $\cos s\ge1-s^2/2$ and $2u/(4+u^2)\le1/2$ for $0\le u\le2$. Thus $f$ has an analytic logarithm on a neighborhood of the closed disk. Cauchy's estimate on $|t|=2$ gives
\[
 |c_j|\le\frac{3}{(j+3)2^j}
 \exp\!\left(\frac{5(j+3)}{36(1-2^{-2/3})}\right).
\]
Summing the geometric majorant gives the stated remainder estimate. By analyticity, \eqref{eq:mf-direct} holds throughout $0\le\alpha\le0.1522$. The terms for $j=1,2,3$ give \eqref{eq:star-asymptotic}.

\subsection*{The screening bound}
Let $\xi$ be the unique positive solution of
\[
 96\int_{2^{-1/3}}^1\!\int_0^1 u t^2(1-t^2)e^{-\xi u t}\,dt\,du
 =(\sqrt[3]{2}-1)\big[7+(1+\xi)e^{-\xi}\big].
\]
The screening bound in Theorem~\ref{thm:1.1} is
\begin{equation}\label{eq:screening-endpoint}
 \alpha_0=\xi\left(\frac{\pi[7+(1+\xi)e^{-\xi}]}{96}\right)^{1/3},
 \qquad
 0.152150158787096<\alpha_0<0.152150158787097 .
\end{equation}

By the overlap formula, the equation for $\xi$ is $L(\xi)=0$, where
\[
 L(x)=\frac{16f(x)}{V_*(0)}-7-(1+x)e^{-x}.
\]
Since $V_*(0)<2$, we have $L(0)=16/V_*(0)-8>0$. The first moment of $\nu$ gives
\[
 L'(x)\le e^{-x}\left(x-\frac{4}{3(\sqrt[3]{2}-1)}\right)<0
 \qquad(0\le x\le1).
\]
For $x\ge1$, the second moment $\int_0^1 t^2\,d\nu(t)=3(1+2^{-2/3})/14$ gives
\[
 \frac{16f(x)}{V_*(0)}\le\frac{16f(1)}{V_*(0)}
 \le\frac{16}{V_*(0)}
 \left(1-\frac{5}{24(1-2^{-2/3})}+\frac{3(1+2^{-2/3})}{28}\right)<5.573<7 .
\]
Thus $L$ has exactly one positive zero.

By Lemma~\ref{lem:2.2}, $2\alpha R(V_*(\alpha))$ increases strictly with $\alpha$. The crossing condition gives
\[
 \begin{aligned}
 \alpha\le\alpha_0
 &\ \Longleftrightarrow\ L\bigl(2\alpha R(V_*(\alpha))\bigr)\ge0\\
 &\ \Longleftrightarrow\
 V_*(\alpha)-2\le\frac{V_*(\alpha)}8
 \left[1-\bigl(1+2\alpha R(V_*(\alpha))\bigr)e^{-2\alpha R(V_*(\alpha))}\right].
 \end{aligned}
\]
At equality, $V_*(\alpha_0)=16/[7+(1+\xi)e^{-\xi}]$ and $2\alpha_0 R(V_*(\alpha_0))=\xi$, which gives \eqref{eq:screening-endpoint}.

To check the enclosure, we evaluate $L$ at two rational points.
In $16f(x)/V_*(0)$ the coefficient of $(-x)^j/j!$ is
$192(1-2^{-(j+2)/3})/[(2^{1/3}-1)(j+2)(j+3)(j+5)]$.
For both $f(x)$ and $e^{-x}$ we use the Taylor polynomials of degrees twenty-one and twenty as lower and upper bounds, respectively. Bracketing $\sqrt[3]{2}$ between
$1.259921049894873164$ and $1.259921049894873165$ by cubing gives
\[
 \begin{aligned}
 4.17&<10^{16}L(0.2380793934143236)<4.86,\\
 -4.31&<10^{16}L(0.2380793934143238)<-3.62 .
 \end{aligned}
\]
These signs bracket the unique zero. Substituting the endpoints and the bounds on $\pi$ from the proof of Lemma~\ref{lem:fission-numerics} into \eqref{eq:screening-endpoint} gives the stated enclosure by cubing. Squaring the lower endpoint gives $\sqrt{5/216}<\alpha_0$.

\begin{lemma}[Numerical bounds for the first fission comparison]\label{lem:fission-numerics}
For $H_1(\alpha,V)=b_\alpha(V)-2b_\alpha(V/2)$ we have
\[
 -0.005862<H_1(0.1522,2)<-0.005861,\qquad
 0.000129<H_1(0.1522,2.0063)<0.000130 .
\]
Hence $V_*(0.1522)<2.0063$. For $0\le\alpha\le0.1522$ and $2\le V\le2.1$,
\[
 \begin{gathered}
 H_1(\alpha,2)>-0.006,\qquad \partial_V H_1(\alpha,V)>0.865,\\
 \left|\frac{V_*(\alpha)}{V_*(0)}
 -\sum_{j=0}^{20}c_j\bigl(2\alpha R(V_*(0))\bigr)^j\right|<1.92\times10^{-17}.
 \end{gathered}
\]
\end{lemma}
\begin{proof}
At both points in the statement, $2\alpha R(V)<1/4$ and $12V<26$. The ball overlap gives
\[
 \begin{aligned}
 &\left|\frac{H_1(\alpha,V)}{4\pi R(V)^2}-1+\sqrt[3]{2}-12V\sum_{j=0}^{10}
 \frac{(-2\alpha R(V))^j(1-2^{-(j+2)/3})}{j!(j+2)(j+3)(j+5)}\right|\\
 &\hspace{15mm}\le\frac{26(1/4)^{11}}{11!\,13\,14\,16}\frac{48}{47}<6\times10^{-17}.
 \end{aligned}
\]
To obtain the two enclosures, we use $3.14159265358979<\pi<3.14159265358980$ and bracket $\sqrt[3]{2},R(V)$ between consecutive multiples of $10^{-12}$ by cubing. We bound each positive factor at the endpoints of its interval before applying $(-1)^j$. The stated bounds on $\pi$ follow from $16\arctan(1/5)-4\arctan(1/239)$ by the alternating series through degree $23$. The normalized overlap $|B[v]\cap(B[v]+y)|/v$ increases with $v$ for $0<|y|<2R(v)$. Thus $-\partial_\alpha D_\alpha(B[v])/v$ increases strictly with $v$, and $H_1(\alpha,2)\ge H_1(0.1522,2)>-0.006$. The unique crossing in $V$ gives $V_*(0.1522)<2.0063$.

From $H_1(0,V)=\tfrac25(36\pi)^{1/3}(1-2^{-2/3})V^{2/3}(V-V_*(0))$,
$\partial_V H_1(0,V)\ge\partial_V H_1(0,2)>1.228$ on $[2,2.1]$ by the same root bounds. The derivative $(b_0-b_\alpha)'(v)$ equals twice the difference of the two potentials on $\partial B[v]$. Thus $\alpha-\alpha^2r/2\le (1-e^{-\alpha r})/r\le\alpha$ gives
\[
 \begin{aligned}
 2\alpha v(1-\alpha R(v))&\le (b_0-b_\alpha)'(v)\le2\alpha v,\\
 \partial_V\big[H_1(0,V)-H_1(\alpha,V)\big]&\le 0.1522(2.1)(1+0.1522R(1.05))<0.350293,\\
 \partial_V H_1(\alpha,V)&>1.228-0.350293>0.865 .
 \end{aligned}
\]
Finally, the same root bounds and the Taylor bounds of degrees $15$ and $14$ for $e^{-x}$ give
\[
 2\alpha R(V_*(0))<0.22783,\quad
 \exp\!\left(\frac{5}{12(1-2^{-2/3})}\right)<3.09,\quad
 2\exp\!\left(-\frac{5}{36(1-2^{-2/3})}\right)>1.374.
\]
Thus the remainder in \eqref{eq:mf-direct} is at most $3(3.09)(0.22783/1.374)^{21}/[24(1-0.22783/1.374)]<1.92\times10^{-17}$.
\end{proof}

\begin{proof}[Proof of Corollary~\ref{cor:gamow-limit}]
Fix $V_{n-1}(0)<V\le V_n(0)$. By Lemma~\ref{lem:2.2}, $V_{n-1}(\alpha)<V<V_n(\alpha)$ for all sufficiently small $\alpha>0$. Hence Theorem~\ref{thm:1.1}\textup{(ii)} and Taylor's formula give
\[
 e_\alpha(V)=n b_\alpha(V/n)=n b_0(V/n)-\frac{V^2}{n}\alpha+O_V(\alpha^2).
\]
Since $0\le(1-e^{-\alpha r})/r\le\alpha$ for $r>0$, we have
$0\le e_0(V)-e_\alpha(V)\le\alpha V^2$. Letting $\alpha\downarrow0$ yields $e_0(V)=n b_0(V/n)$.

Suppose $E$ attains $e_0(V)$. By dominated convergence,
\[
 \frac{V^2}{n}=\lim_{\alpha\downarrow0}\frac{e_0(V)-e_\alpha(V)}{\alpha}
 \ge\lim_{\alpha\downarrow0}\frac{F_0(E)-F_\alpha(E)}{\alpha}
 =\iint_{E\times E}1\,dx\,dy=V^2 .
\]
Thus $n=1$, or equivalently $V\le V_*(0)$. In this range $e_0(V)=b_0(V)$, and Lemma~\ref{lem:4.2} gives uniqueness up to translation. This recovers the classical theorem of Chodosh and Gianocca~\cite[Theorem~1.1]{r3}. The assertion for $F_\alpha$ follows from \eqref{eq:1.2} and the strict increase of $V_*(\alpha)$.

Every component of a generalized Gamow minimizer is a classical minimizer at its own volume, hence a ball. The volume-exchange argument above forces equal volumes, and comparison of adjacent counts gives \textup{(ii)}. At $V=V_n(0)$, the two families have equal Coulomb energy, whereas
\[
 (n+1)b_\alpha(V/(n+1))-n b_\alpha(V/n)
 =\frac{V^2}{n(n+1)}\alpha+O_V(\alpha^2)>0
\]
for all sufficiently small $\alpha>0$. This proves the selection assertion.

For $\alpha_j\downarrow0$ and $V^{(j)}\to V>0$, every minimizing count $n$ at $(\alpha_j,V^{(j)})$ satisfies
\[
 (36\pi)^{1/3}(V^{(j)})^{2/3}n^{1/3}\le e_{\alpha_j}(V^{(j)})\le b_0(V^{(j)}).
\]
The counts are uniformly bounded. We take a subsequence with a common count $n$, denote its components by $E_{j,1},\ldots,E_{j,n}$, and pass to the limit in
$n b_{\alpha_j}(V^{(j)}/n)\le k b_{\alpha_j}(V^{(j)}/k)$ for each $k\ge1$ to see that the limiting family minimizes Gamow's energy. After centering the balls, we obtain
\[
 \sum_{i=1}^n |E_{j,i}\mathbin{\triangle}B[V/n]|=|V^{(j)}-V|\longrightarrow0.
\]

Let $0<\alpha\le\alpha_0$. Lemmas~\ref{lem:2.2} and~\ref{lem:fission-numerics} give $V_*(\alpha)\le V_*(0.1522)<2.0063$.
At $r=R(V_*(0))$, the integral in \eqref{eq:2.2}, including the factor $\pi$, is at least
$4V_*(0) e^{-2\alpha R(V_*(0))}/5>1$, since $R(V_*(0))<1$ and $V_*(0)>7/4$. Hence $v_\alpha<V_*(0)$.

If $n$ minimizes at $(\alpha,V)$, then $V/n\le V_*(\alpha)$ by \eqref{eq:1.2}. Subadditivity and comparison with one or two Coulomb balls give
\[
 0\le\frac{e_0(V)-e_\alpha(V)}{V}
 \le\frac{e_0(V/n)}{V/n}-q_\alpha(V/n)
 \le\begin{cases}
 q_0(V/n)-q_\alpha(V/n),&V/n\le V_*(0),\\
 q_0(V/(2n))-q_\alpha(V/n),&V_*(0)\le V/n\le V_*(\alpha).
 \end{cases}
\]
As a function of $V/n$, the first branch increases strictly by the overlap formula for $(1-e^{-\alpha r})/r$. The second decreases strictly since $V/(2n)<5/4$ and $V/n>v_\alpha$. They agree at $V/n=V_*(0)$. One ball attains this bound at $V=V_*(0)$. If $V=nV_*(0)$ with $n\ge2$, then
\[
 V_*(0)/2<V/(n+1)<V_*(0),\qquad q_0(V/(n+1))<q_0(V_*(0)/2)=q_0(V_*(0)).
\]
Thus $n+1$ equal Coulomb balls have strictly lower energy than $n$ equal balls, so equality requires $V=V_*(0)$. From the ball overlap formula we obtain
\[
 \frac{b_0(V_*(0))-b_\alpha(V_*(0))}{V_*(0)}
 =4\pi\int_0^{2R(V_*(0))}r(1-e^{-\alpha r})
 \left(1-\frac{3r}{4R(V_*(0))}+\frac{r^3}{16R(V_*(0))^3}\right)dr .
\]
Expanding the integrand term by term, we obtain \eqref{eq:limit}, which also holds at $\alpha=0$.
\end{proof}

\section{A screened capacitary estimate for large drops}\label{sec:3}

For the Coulomb energy, Kn\"upfer and Muratov~\cite{KMgeneral} and Lu and Otto~\cite[Theorem~2]{LO} proved nonattainment at sufficiently large volumes. The plane-cutting argument of Frank, Killip and Nam~\cite{FKN} gives the explicit range $V>4$ in the normalization of \eqref{eq:1.1}. Schulz~\cite[Theorem~1.1]{Schulz26} improved this range to $V\ge15/4$, and Chodosh and Gianocca~\cite[Theorem~1.1]{r3} obtained the sharp threshold $V_*(0)$.

In this section, we bound the volume of a classical minimizer at positive screening rates. We derive a curvature estimate from the screened capacitary potential and compare the energy with that of separated balls.

In the normalization \eqref{eq:1.1}, we write
\[
 D_K(E)=\iint_{E^2}K(|x-y|)\,dx\,dy,\qquad F_K(E)=P(E)+D_K(E),\qquad
 w_K(x)=\int_E K(|x-y|)\,dy.
\]
In particular, the Yukawa potential is
\[
 w_\alpha(x)=\int_E\frac{e^{-\alpha|x-y|}}{|x-y|}\,dy .
\]
We take $H$ to be the sum of the outward principal curvatures, so $H=2/R$ on $\partial B_R$.

We assume $0<K(r)\le1/r$ and that $rK(r)$ is nonincreasing. We obtain subadditivity by separating bounded competitors. By truncating along spheres of vanishing section area, we extend subadditivity to finite-energy sets, since $F_K(tE)\le t^5F_K(E)$ for $t\ge1$. For a classical minimizer $E$ of volume $V$ and $x$ in its closed measure support, set $f(t)=|E\cap B_t(x)|$. We remove $E\cap B_t(x)$ and rescale the remainder. For almost every $t$ with $f(t)<V$, this gives
\[
 P(E;B_t(x))\le f'(t)+[1-(1-f(t)/V)^{5/3}]F_K(E)
 \le f'(t)+\frac{5F_K(E)}{3V}f(t).
\]
The isoperimetric inequality gives $(36\pi)^{1/3} f(t)^{2/3}\le 2 f'(t)+5F_K(E)f(t)/(3V)$. Integrating, we obtain
\[
 f(t)^{1/3}\ge\frac{3V(36\pi)^{1/3}}{5F_K(E)}
 \left(1-e^{-5F_K(E)t/(18V)}\right)\qquad(f(t)<V).
\]
Thus $\inf_x |E\cap B_1(x)|>0$ on the support. Since $|E|<\infty$, the support is bounded.

For the kernels used here, $K(r)\le1/r$ and $|K'(r)|\lesssim r^{-2}$ locally, including the piecewise smooth kernel of Section~4. Thus $w_K$ is bounded and $C^1$. The interaction changes by $O(|E\triangle E'|)$ for competitors of bounded volume. The volume-fixing argument then gives perimeter quasi-minimality. Three-dimensional regularity and the curvature equation then give $\partial E\in C^2$~\cite{r5,r6,r1}. For the Coulomb and Yukawa kernels, $\Delta w_\alpha(x)=\alpha^2w_\alpha(x)-4\pi\mathbf1_E(x)$. For the piecewise kernel, $\Delta K$ is a finite signed measure supported at the origin and on a sphere. Hence $\Delta w_K\in L^\infty$ in all cases. Interior elliptic estimates and the boundary equation yield $w_K\in C^{1,\gamma}_{\rm loc}$ for $0<\gamma<1$ and $\partial E\in C^3$. Positivity of $K$ and subadditivity imply that $E$ is connected. With volume multiplier $\lambda$,
\[
 H(x)+2w_K(x)=\lambda\quad(x\in\partial E),\qquad
 2\pi\operatorname{diam}(S)<\int_S H_+(x)\,dA(x),
\]
where the diameter estimate holds for every outward-oriented connected closed embedded surface $S$ by Topping~\cite[Theorem~1.4]{r7}.

We pass to the half-pair energy by dilation. For $|E|=V$,
\[
 \big|2^{1/3}E\big|=2V,\qquad
 P(2^{1/3}E)+\tfrac12D_{2^{-1/3}\alpha}(2^{1/3}E)=2^{2/3}F_\alpha(E).
\]

Agostiniani and Mazzieri~\cite{AM20} established monotonicity formulas for the level sets of harmonic capacitary potentials. In the following lemma we adapt the curvature estimate of Chodosh and Gianocca~\cite[Lemma~2.1]{r3} to the exterior equation $\Delta u=b^2u$.

\begin{lemma}[A screened capacitary curvature estimate]\label{lem:screened-capacity}
Let $b>0$ and let $\Omega\subset\mathbb R^3$ be a bounded connected $C^3$ domain of volume $W$. Let $u\in C(\mathbb R^3)$ solve
\[
 u=1\ \text{on }\overline\Omega,\qquad \Delta u=b^2u\ \text{in }\mathbb R^3\setminus\overline\Omega,\qquad
 \lim_{|x|\to\infty}u(x)=0 .
\]
With the exterior trace of $\nabla u$ on $\partial\Omega$, we have
\[
 \int_{\partial\Omega}(H+14b)|\nabla u|\,dA
 \ge \frac4{P(\Omega)}\left(\int_{\partial\Omega}|\nabla u|\,dA\right)^2
 -8\pi-b^2P(\Omega)-14b^3W.
\]
If $P(\Omega)+\tfrac12D_b(\Omega)\le hW$ and
\[
 H(x)+w_b(x)=\lambda\quad (x\in\partial\Omega),\qquad
 w_b(x)=\int_\Omega\frac{e^{-b|x-y|}}{|x-y|}\,dy ,
\]
then
\begin{equation}\label{eq:screened-large}
 1-\frac2W\le \frac{(5h/3+14b)^3}{432\pi}+\frac{2b^2h+14b^3}{4\pi}.
\end{equation}
\end{lemma}
\begin{proof}
By the maximum principle and Hopf lemma, we have $0<u<1$ in the complement and $|\nabla u|>0$ on $\partial\Omega$. In the sense of distributions,
\[
 (-\Delta+b^2)u=|\nabla u|\,dA\big|_{\partial\Omega}+b^2\mathbf1_\Omega\,dx.
\]
The Green function $e^{-b|x|}/(4\pi|x|)$ has gradient of $L^1(\mathbb R^3)$ norm $2/b$. By convolution, we obtain
\[
 \int_{\Omega^c}|\nabla u|\,dx\le \frac2b\left(\int_{\partial\Omega}|\nabla u|\,dA+b^2W\right).
\]
On a regular level surface $\Sigma$, we take the normal $-\nabla u/|\nabla u|$ and denote the Gauss curvature by $K$. Following Chodosh and Gianocca~\cite[Lemma~2.1]{r3}, we use the level-set identity and the Bochner formula to obtain
\[
 \begin{aligned}
 \nabla|\nabla u|\cdot\nabla u&=|\nabla u|(H|\nabla u|+b^2u),\\
 \Delta|\nabla u|&=|\nabla u|\bigl(b^2+H^2-2K+\bigl|\nabla_\Sigma\log|\nabla u|\bigr|^2\bigr).
 \end{aligned}
\]
Combining these identities, we obtain
\[
 \operatorname{div}\left(\nabla|\nabla u|-4|\nabla u|\frac{\nabla u}{u}\right)
 =|\nabla u|\left[\left(H-\frac{2|\nabla u|}{u}\right)^2
 +\bigl|\nabla_\Sigma\log|\nabla u|\bigr|^2-2K-7b^2\right].
\]
We extend the right-hand side by zero at critical points. It bounds the divergence from below in the sense of distributions. Indeed, for $\varepsilon>0$ we have
\[
 \Delta\sqrt{|\nabla u|^2+\varepsilon^2}
 =\frac{|D^2u|^2+b^2|\nabla u|^2}{(|\nabla u|^2+\varepsilon^2)^{1/2}}
 -\frac{|D^2u\,\nabla u|^2}{(|\nabla u|^2+\varepsilon^2)^{3/2}}\ge0 .
\]
Fatou's lemma yields the lower bound for $\Delta|\nabla u|$ and local integrability of
$|\nabla u|\bigl(H^2-2K+\bigl|\nabla_\Sigma\log|\nabla u|\bigr|^2\bigr)$.
The field $4|\nabla u|\nabla u/u$ is locally Lipschitz. Analyticity on each complementary component implies that the critical set has measure zero.

For each regular $0<s<1$ the bounded superlevel set $\{u>s\}$ is connected, since a component disjoint from $\overline\Omega$ would have a positive interior maximum. Its outer boundary is connected. Every inner boundary $\Sigma$ faces a bounded cavity by separation of closed embedded surfaces. The Gauss map restricted to the cavity's supporting points covers $\mathbb S^2$, and both principal curvatures there are nonnegative in the cavity's outward orientation. With the outward normal to $\{u>s\}$, the area formula and $H_-^2\ge4K$ at those points give $\int_\Sigma H_-^2\,dA\ge16\pi$. Gauss--Bonnet gives $\int_\Sigma K\,dA\le4\pi$ on every component. Since $(H-2|\nabla u|/u)^2\ge H_-^2$, the inner components contribute nonnegatively, and on the full level we obtain
\[
 \int_{\{u=s\}}\bigl[(H-2|\nabla u|/u)^2-2K\bigr]\,dA\ge-8\pi.
\]
We integrate the distributional inequality over $\Omega^c$ and apply the coarea formula. The flux error from radial cutoffs vanishes at infinity, since the compactly supported positive source gives $u\asymp e^{-b|x|}/|x|$ and $|\nabla u|+|D^2u|=O(e^{-b|x|}/|x|)$. The outward flux from the complement on $\partial\Omega$ is $H|\nabla u|+b^2-4|\nabla u|^2$. Hence
\[
 \int_{\partial\Omega}(H|\nabla u|+b^2-4|\nabla u|^2)\,dA
 \ge-8\pi-7b^2\int_{\Omega^c}|\nabla u|\,dx.
\]
The gradient bound and the Cauchy--Schwarz inequality
\[
 \left(\int_{\partial\Omega}|\nabla u|\,dA\right)^2
 \le P(\Omega)\int_{\partial\Omega}|\nabla u|^2\,dA
\]
prove the first assertion.

Integrating the representation of $u$ over $\Omega$, we obtain
\[
 \int_{\partial\Omega}w_b(x)|\nabla u(x)|\,dA(x)=4\pi W-b^2D_b(\Omega).
\]
Substituting $H(x)=\lambda-w_b(x)$ into the first inequality, we find
\[
 \begin{aligned}
 &4\pi(W-2)-b^2\bigl(D_b(\Omega)+P(\Omega)\bigr)-14b^3W\\
 &\quad\le(\lambda+14b)\int_{\partial\Omega}|\nabla u|\,dA
 -\frac4{P(\Omega)}\left(\int_{\partial\Omega}|\nabla u|\,dA\right)^2 .
 \end{aligned}
\]
The virial identity gives $\lambda\le5h/3-P(\Omega)/W$. Completing the square and using $s(1-s)_+^2\le4/27$ for $s\ge0$, we bound the right-hand side by
\[
 \frac{P(\Omega)}{16}\left(\frac{5h}{3}+14b-\frac{P(\Omega)}{W}\right)_+^2
 \le\frac{W}{108}\left(\frac{5h}{3}+14b\right)^3.
\]
Since $D_b(\Omega)+P(\Omega)\le2hW$, this proves \eqref{eq:screened-large}.
\end{proof}

\begin{lemma}[Numerical bounds for large volumes]\label{lem:large-numerics}
For $9/4\le v\le11/4$ and $0\le b\le0.121$,
\[
 (36\pi/v)^{1/3}(1+v/5)<5.352,\qquad \tfrac98 e^{-2b}>0.88.
\]
If also $0\le h\le5.352-0.88b$, then
\[
 \frac{(5h/3+14b)^3}{432\pi}+\frac{2b^2h+14b^3}{4\pi}
 <0.85205<\frac67.
\]
\end{lemma}
\begin{proof}
Since $[(1+v/5)^3/v]'=(1+v/5)^2(2v/5-1)/v^2$, the maximum occurs at an endpoint. At both endpoints we have
$36(3.14160)(1+v/5)^3<(5.352)^3v$. Taylor's inequality gives
\[
 \tfrac98 e^{-2b}\ge\tfrac98\left(1-0.242+\tfrac{0.242^2}{2}-\tfrac{0.242^3}{6}\right)
 =0.8830349085>0.88.
\]
Using $5h/3+14b\le5(5.352)/3+(14-5(0.88)/3)b$, $b\le0.121$ and $\pi>3.14159$, we bound the left-hand side of the second inequality by
\[
 \frac{[5(5.352)/3+(14-5(0.88)/3)\,0.121]^3}{432(3.14159)}
 +\frac{2(5.352)(0.121)^2+14(0.121)^3}{4(3.14159)}
 <0.85205 .
\]
\end{proof}

\begin{proposition}\label{prop:large14}
For $0\le b\le0.121$, every classical minimizer $\Omega$ of $P(\Omega)+\tfrac12D_b(\Omega)$ has volume $W<14$.
\end{proposition}
\begin{proof}
For $b=0$, Frank, Killip and Nam~\cite{FKN} proved nonattainment for $W>8$. For $0<b\le0.121$ suppose that $\Omega$ minimizes at volume $W\ge14$. We choose $n$ to be the nearest integer to $2W/5$. Then
\[
 n\ge5,\qquad \left|\frac Wn-\frac52\right|\le\frac5{4n},\qquad
 \frac94\le\frac Wn\le\frac{11}4 .
\]
A ball of volume $W/n$ has radius less than one, and $(1-e^{-br})/r\ge be^{-2b}$ for $0<r\le2$. Comparing with $n$ separated balls and applying Lemma~\ref{lem:large-numerics}, we obtain
\[
 \frac{P(\Omega)+\tfrac12 D_b(\Omega)}{W}
 \le\left(\frac{36\pi n}{W}\right)^{1/3}\left(1+\frac{W}{5n}\right)
 -\frac{W}{2n}b e^{-2b}\le5.352-0.88b .
\]
By \eqref{eq:screened-large} with $h=5.352-0.88b$ and Lemma~\ref{lem:large-numerics}, $1-2/W<6/7$, contradicting $W\ge14$.
\end{proof}

\section{Spherical rigidity and global minimizers}\label{sec:4}

In this section, we use diameter bounds and rearrangement inequalities to prove that every classical minimizer in the screening range of the main theorem is a ball. We then apply the classification of optimal spherical partitions to determine the generalized minimizers.

\begin{lemma}[A capacitary estimate for screened stationary domains]\label{lem:4.1}
Let $\Omega$ be a bounded connected $C^3$ domain of volume $W$, stationary for
$P(\Omega)+\tfrac12D_b(\Omega)$ at fixed volume. We write $H(x)+w_b(x)=\lambda$ for $x\in\partial\Omega$, with
$H$ the sum of the outward principal curvatures and $w_b(x)=\int_\Omega e^{-b|x-y|}/|x-y|\,dy$. For every $h\ge0$,
\[
 (\lambda+bWe^{-h})\sqrt{P(\Omega)/(4\pi)}
 \ge G\big(W(1+h)e^{-h}\big),\qquad
 G(z)=\begin{cases} z+2,&0\le z\le6,\\ 4\sqrt{z-2},&z\ge6.\end{cases}
\]
\end{lemma}
\begin{proof}
We fill the bounded complementary components of $\Omega$ to obtain $K$.
Its equilibrium measure $\mu$ has mass $\operatorname{Cap}(K)$ and Newtonian potential one on $K$. Thus
\[
 \int_\Omega\int_{\partial K}\frac{d\mu(y)\,dx}{|x-y|}=W.
\]
We apply Jensen's inequality to $t\mapsto te^{-b/t}$ with respect to
$dx\,d\mu(y)/(W\operatorname{Cap}(K))$ and use the tangent to the exponential at $-h$ to obtain
\[
 \int_{\partial K}w_b(y)\,d\mu(y)\ge We^{-b\operatorname{Cap}(K)}
 \ge We^{-h}\big(1+h-b\operatorname{Cap}(K)\big).
\]
On $\partial K$ the outward curvatures of $K$ and $\Omega$ agree. By
Chodosh and Gianocca~\cite[Lemma~2.1 and proof of Proposition~2.4]{r3},
\[
 \int_{\partial K}H(y)\,d\mu(y)\ge\max\{2,16\pi \operatorname{Cap}(K)^2/P(\Omega)-2\}.
\]
After integrating $H(y)+w_b(y)=\lambda$ against $\mu$, we apply the following identity at $z=W(1+h)e^{-h}$, using $t=\operatorname{Cap}(K)\sqrt{4\pi/P(\Omega)}$ as a competitor.
\[
 \inf_{t>0}\max\{(z+2)/t,\,4t+(z-2)/t\}=G(z).
\]
The two terms are equal at $t=1$. The minimizing $t$ is $1$ for $z\le6$
and $\sqrt{z-2}/2$ for $z\ge6$.
\end{proof}

We use the auxiliary kernel
\[
 J(r)=\max\{r^{-1}-0.139,\,0.001r^{-1}\}.
\]

\begin{lemma}[Numerical diameter and perimeter bounds]\label{lem:diameter-numerics}
Let $E$ minimize $F_K(E)$ at volume $V$. If $K(r)=J(r)$ and $V_*(0)\le V\le2$, or
$K(r)=e^{-\alpha r}/r$, $0\le\alpha\le0.1522$ and $V_*(0)\le V\le2.1$, then
$\operatorname{diam}E<7.145<7.15<999/139$. Moreover,
\[
 K(r)=e^{-\alpha r}/r,\quad 2\le V\le2.1
 \quad\Longrightarrow\quad \tfrac12\big(P(E)-P(B[V])\big)<0.859 .
\]
We also use the bounds
\begin{equation}\label{eq:diam-scalars}
 \begin{gathered}
 1.756<V_*(0)<2,\qquad R(2.1)<0.795,\\
 \frac{4(36\pi)^{1/3}(1-2^{-2/3})(2-V_*(0))}{5\,2^{4/3}}<0.13861<0.139 .
 \end{gathered}
\end{equation}
\end{lemma}
\begin{proof}
For a set $A$ of positive finite volume, the isoperimetric inequality gives
\[
 S(A):=\left(\frac{P(A)}{P(B[|A|])}\right)^{1/2}\ge1,\qquad
 \frac{P(E)}{V}=\frac{3S(E)^2}{R(V)} .
\]
For the auxiliary kernel $J$ we take $(\alpha,\gamma)=(0,0.139)$, and for the Yukawa kernel we take $\gamma=\alpha$.
Let $d(v)=[0.865(v-2)-0.006]_+$. It vanishes for $v\le2$, and Lemma~\ref{lem:fission-numerics} gives $d(V)\le[H_1(\alpha,V)]_+$ for $2\le V\le2.1$. Comparing with one ball and with two separated balls, and applying rearrangement to the potential $w_K(x)$, we obtain
\[
 \begin{aligned}
 \frac{F_K(E)}{V}&\le\frac{3(1+2V/5)}{R(V)}-\gamma V+\frac{18\alpha^2VR(V)}{35}-\frac{d(V)}{V},\\
 w_K(x)&\le 2\pi R(V)^2-\gamma V+\frac{3\alpha^2VR(V)}8 .
 \end{aligned}
\]
Here $2R(V)<999/139$ for $J$. For the Yukawa kernel we use $e^{-s}\le1-s+s^2/2$ and the ball integrals
$V^{-2}\iint_{B[V]^2}|x-y|\,dx\,dy=36R(V)/35$ and
$V^{-1}\int_{B[V]}|x|\,dx=3R(V)/4$.
By dilation,
\[
 \lambda\le\frac{5F_K(E)}{3V}-\frac{P(E)}{V}-\frac{\alpha}{3V}\iint_{E^2}e^{-\alpha|x-y|}\,dx\,dy .
\]
Here $rJ'(r)\le-J(r)$ almost everywhere. In the equilibrium-measure argument above,
$H(x)+2w_K(x)=\lambda$, $K(r)\ge1/r-\gamma$ and $2V\le4.2<6$ yield
$(\lambda+2\gamma V)R(V)S(E)\ge 2V+2$. Using the formula for $P(E)/V$ gives
\begin{equation}\label{eq:cap-quadratic}
\begin{aligned}
 &(S(E)-1)\big[4-2V+9(S(E)-1)+3(S(E)-1)^2\big]\\
 &\quad\le R(V)S(E)\left[\frac{\gamma V}{3}+\frac{6\alpha^2VR(V)}7-\frac{5d(V)}{3V}
       -\frac{\alpha}{3V}\iint_{E^2}e^{-\alpha|x-y|}\,dx\,dy\right].
\end{aligned}
\end{equation}

Fix consecutive endpoints $u<v$ of $1.756<2<2.05<2.1$, with $u\le V\le v$.
Since $(1+2V/5)/R(V)$ increases for $V>5/4$ and $0\le\alpha,\gamma\le0.1522$, we have
\[
 \begin{aligned}
 \lambda+\frac{P(E)}{V}&\le A(u,v):=\frac53\left[\frac{3(1+2v/5)}{R(v)}+\frac{18(0.1522)^2 v R(v)}{35}
              -\frac{d(u)}{v}\right],\\
 w_K(x)&\le U(v):=2\pi R(v)^2+\frac{3(0.1522)^2 vR(v)}{8}.
 \end{aligned}
\]
For $0\le w\le1$ set
\[
\begin{aligned}
 k_{u,v}(w)&=\left[0.1522\,vR(v)\left(\frac{w}{3}+\frac{6(0.1522)R(v)}7\right)-\frac{5R(u)d(u)}{3v}\right]_+,\\
 X_{u,v}(w)&=\frac{2[v-2]_++k_{u,v}(w)+\sqrt{(2[v-2]_++k_{u,v}(w))^2+36k_{u,v}(w)}}{18}.
\end{aligned}
\]
From \eqref{eq:cap-quadratic} we obtain
$9(S(E)-1)^2\le k_{u,v}(1)+(2[v-2]_++k_{u,v}(1))(S(E)-1)$, hence $S(E)-1\le X_{u,v}(1)$.
For the Yukawa kernel,
$\iint_{E^2} e^{-\alpha|x-y|}\,dx\,dy\ge V^2 e^{-\alpha\operatorname{diam} E}$
gives $S(E)-1\le X_{u,v}(1-e^{-0.1522\operatorname{diam}E})$.

\smallskip\noindent\emph{Claim.}
For each of the three intervals and $0<p\le3(1+X_{u,v}(1))^2/R(u)$, we have
\[
\begin{aligned}
 p&<4.968<5.772<A(u,v)/2,\\
 \frac{v}{2\pi}\left[p\big(A(u,v)-p\big)-
 \min\!\left\{2,\frac{A(u,v)-p}{U(v)}\right\}(12\pi/p-0.1522\,vp)\right]&<7.145 .
\end{aligned}
\]
For $u\ge2$ we also have
$2\pi R(v)^2\big[(1+X_{u,v}(1-e^{-1.08823}))^2-1\big]<0.859$.

To prove the claim, we use $3.14159265358<\pi<3.14159265360$.
We enclose each square or cube root between consecutive multiples of $10^{-9}$ by comparing their powers with the radicand. For the exponentials we use
\[
 \sum_{j=0}^{15}\frac{(-y)^j}{j!}\le e^{-y}\le
 \sum_{j=0}^{14}\frac{(-y)^j}{j!}.
\]
Evaluating at the three consecutive endpoint pairs gives
$3(1+X_{u,v}(1))^2/R(u)<4.968$ and $A(u,v)/2>5.772$.
For $0<p\le4.968$, $p(A(u,v)-p)$ increases. Both factors of the subtracted product are positive and nonincreasing, since $0.1522(2.1)(4.968)^2<12\pi$.
We therefore evaluate the second expression at $p=3(1+X_{u,v}(1))^2/R(u)$.
We obtain an upper bound of $7.144452$ for the diameter expression (largest at $u=2.05$) and $0.858756$ for the perimeter expression when $u\ge2$ (largest at $u=2$). The same root bounds and \eqref{eq:volumes-zero} give \eqref{eq:diam-scalars}.

By Chodosh and Ruohoniemi~\cite[Theorem~6, (12)]{r4},
$P(E)\int_{\partial E}w_0(x)\,dA(x)\ge12\pi V^2$. Hence
\[
 \begin{aligned}
 \int_{\partial E}w_K(x)\,dA(x)&\ge \frac{12\pi V^2}{P(E)}-\gamma VP(E),\\
 H_+(x)&\le A(u,v)-\frac{P(E)}V-
 \min\!\left\{2,\frac{A(u,v)-P(E)/V}{U(v)}\right\}w_K(x)\quad (x\in\partial E).
 \end{aligned}
\]
We apply Topping's inequality to the connected outer boundary and integrate the last bound over $\partial E$. Since $P(E)/V=3S(E)^2/R(V)\le 3(1+X_{u,v}(1))^2/R(u)$, the claim at $p=P(E)/V$ gives
\[
 \begin{aligned}
 \frac{2\pi\operatorname{diam}E}{V}
 &\le\frac{P(E)}{V}\left(A(u,v)-\frac{P(E)}{V}\right)\\
 &\quad-\min\!\left\{2,\frac{A(u,v)-P(E)/V}{U(v)}\right\}
 \left(\frac{12\pi V}{P(E)}-0.1522\,v\,\frac{P(E)}{V}\right)
 <\frac{2\pi(7.145)}{v}.
 \end{aligned}
\]
It follows that $\operatorname{diam}E<7.145$. For the Yukawa kernel and $2\le V\le2.1$, we also obtain
\[
 \begin{aligned}
 \tfrac12\big(P(E)-P(B[V])\big)&=2\pi R(V)^2(S(E)^2-1)\\
 &\le2\pi R(v)^2\big[(1+X_{u,v}(1-e^{-1.08823}))^2-1\big]<0.859.
 \end{aligned}
\]
\end{proof}

\begin{lemma}[Spherical rigidity through volume two]\label{lem:4.2}
For $0\le\alpha\le0.1522$ and $0<V\le2$, every classical minimizer of $F_\alpha$ at volume $V$ is a ball.
\end{lemma}
\begin{proof}
We first consider a bounded connected $C^3$ domain $E$ stationary for $F_0$ at volume $0<V\le2$, with $F_0(E)\le b_0(V)$. The equilibrium measure estimate and the dilation identity used in \eqref{eq:cap-quadratic} give
\[
 2V+2\le\lambda R(V)S(E)
 =\left(\frac{5F_0(E)}{3V}-\frac{P(E)}{V}\right)R(V)S(E)
 \le (5+2V-3S(E)^2)S(E).
\]
Indeed, the equilibrium measure estimate uses only $2V\le6$ in this case. Thus
\[
 (S(E)-1)\big[4-2V+9(S(E)-1)+3(S(E)-1)^2\big]\le0.
\]
Since $S(E)\ge1$ by isoperimetry, we obtain $S(E)=1$, so $E$ is a ball. In particular, every classical Coulomb minimizer of volume at most two is a ball.

For $0<V\le V_*(0)$, every component of a generalized Coulomb minimizer is therefore a ball. By the spherical partition result of Section~2, one ball attains $e_0(V)$, even at $V=V_*(0)$, where two equal balls also minimize in the generalized sense. Hence $B[V]$ is the unique classical minimizer up to translation in this range.

We apply rearrangement to $(1-e^{-\alpha r})/r=\int_0^\alpha e^{-tr}\,dt$ to obtain
\begin{equation}\label{eq:4.1}
 F_\alpha(E)-F_\alpha(B[V])\ge F_0(E)-F_0(B[V]).
\end{equation}
This proves the assertion for $V\le V_*(0)$. On the same range, rearrangement for $r^{-1}-J(r)=\min\{0.139,0.999/r\}$ gives spherical rigidity for $J$.

Suppose $V_*(0)\le V\le2$. By Lemma~\ref{lem:diameter-numerics}, every
classical $J$-minimizer $E$ has $\operatorname{diam}E<999/139$. Thus
$D_J(A)=D_0(A)-0.139V^2$ for $A=E$, $A=B[V]$ and every sufficiently small volume-preserving deformation $A$ of $E$. It follows that $E$ is Coulomb stationary and $F_0(E)\le b_0(V)$. By the first step of the proof, $E$ is a ball.

Each component of a generalized $J$-minimizer at $V\le2$ is therefore a ball.
Its energy at volume $v$ is $g(v)=(36\pi)^{1/3}v^{2/3}(1+2v/5)-0.139v^2$.
Since $g^{(4)}(v)=(36\pi)^{1/3}(16v-56)/(81v^{10/3})<0$ on $(0,2]$, the volume-exchange argument of Section~2 shows that all components have the same volume.
Since $(g(v)/v)'<0$ on $(0,V/2]\subset(0,1]$, we have
$ng(V/n)\ge2g(V/2)$ for $n\ge2$. For $V_*(0)\le V\le2$ we have
\[
 g(V)-2g(V/2)
 =\tfrac25(36\pi)^{1/3}(1-2^{-2/3})V^{2/3}(V-V_*(0))-0.139V^2/2<0,
\]
since $(V-V_*(0))/V^{4/3}$ increases here and \eqref{eq:diam-scalars} applies
at $V=2$. Thus $B[V]$ uniquely minimizes $F_J(E)$ up to translation.
For a classical Yukawa minimizer $E$ in this range,
$\max\{\operatorname{diam}E,2R(V)\}<999/139$. Consequently
$F_0(E)-F_0(B[V])=F_J(E)-F_J(B[V])$, and \eqref{eq:4.1} gives $E=B[V]$ up to translation.
\end{proof}

\begin{lemma}[Comparison of the screened and Coulomb rearrangement deficits]
\label{lem:screened-deficit}
Let $0<\alpha\le0.1522$, $|E|=V\in[2,2.1]$ and $\operatorname{diam}E\le7.2$. Then
\[
 D_\alpha(B[V])-D_\alpha(E)\le
 \frac{7+(1+2\alpha R(V))e^{-2\alpha R(V)}}8\bigl(D_0(B[V])-D_0(E)\bigr),
\]
with strict inequality unless $E$ is a translate of $B[V]$ up to a null set.
\end{lemma}
\begin{proof}
We translate $E$ so that its barycenter is the origin. The Coulomb potential of $B[V]$ at $x$ is
$2\pi(R(V)^2-|x|^2/3)+(2\pi/3)\Phi(|x|)$, where
\[
 \Phi(s)=\begin{cases}
 0,&s\le R(V),\\ s^2-3R(V)^2+2R(V)^3/s,&s>R(V) .
 \end{cases}
\]
We expand the Coulomb energy about the ball. The quadratic form on $\mathbf1_E-\mathbf1_{B[V]}$ is strictly positive unless $|E\mathbin{\triangle}B[V]|=0$, since the Coulomb kernel has Fourier multiplier $4\pi/|\xi|^2$ in the angular-frequency convention. Hence
\[
 D_0(B[V])-D_0(E)\le\frac{4\pi}{3}\left[
 \int_E\bigl(|x|^2-\Phi(|x|)\bigr)\,dx-\int_{B[V]}|x|^2\,dx\right].
\]
The inequality is strict whenever $|E\mathbin{\triangle}B[V]|>0$.

Set $a(s)=\Phi(s)/s^2$ for $s>0$ and $a(0)=0$. For any two points $x,y$ at distance $r$, we claim that
\[
 Q(x,y):=\bigl(a(|x|)x-a(|y|)y\bigr)\cdot(x-y)\ge
 \begin{cases}
 4\Phi(r/2),&r\le3R(V),\\
 r(r-9R(V)/4),&r\ge3R(V) .
 \end{cases}
\]
The second bound follows from
\[
 \sup_{s\ge0}s|1-a(s)|
 =\max\left\{R(V),\sup_{s\ge R(V)}(3R(V)^2/s-2R(V)^3/s^2)\right\}=9R(V)/8.
\]
To prove the first bound for $0<r\le3R(V)$, we put $u=x\cdot(x-y)/r$, $v=y\cdot(x-y)/r=u-r$ and $\tau(s)=sa(s)$.
If $u\ge v\ge0$, then $|x|\ge\max\{|y|,r\}$ and $a$ is nondecreasing, so
$Q(x,y)/r\ge ra(r)\ge2\tau(r/2)$. By reflection we obtain the same bound for $0\ge u\ge v$.
If $u\ge0\ge v$, then $Q(x,y)/r\ge\tau(u)+\tau(-v)$. The function $\tau$ is nondecreasing and convex on $[0,2R(V)]$, since $\tau(s)=0$ on $[0,R(V)]$, $\tau'(R(V))=0$ and
$\tau''(s)=6R(V)^2(2R(V)-s)/s^4$ on $(R(V),2R(V))$. Hence
\[
 \tau(u)+\tau(-v)\ge
 \begin{cases}
 2\tau(r/2),&\max\{u,-v\}\le2R(V),\\
 \tau(2R(V))=R(V)>2\tau(3R(V)/2),&\max\{u,-v\}>2R(V) .
 \end{cases}
\]
In the second case we use the monotonicity of $\tau$ beyond $2R(V)$, where $\tau(s)=s-3R(V)^2/s+2R(V)^3/s^2$. This proves the first bound, including $r=0$.

Set $G_\alpha(r)=(1-e^{-\alpha r})/r$. Since $-G_\alpha'(r)=\int_0^\alpha t e^{-tr}\,dt$, we have
\[
 -\frac{G_\alpha'(2R(V))}{4R(V)}=\frac{1-(1+2\alpha R(V))e^{-2\alpha R(V)}}{16R(V)^3}>0 .
\]
Hence $G_\alpha(r)-\frac{G_\alpha'(2R(V))}{4R(V)}r^2$ is nonincreasing on $[0,2R(V)]$. We extend this function by its value at $2R(V)$ to obtain a kernel $J_*(r)$ on $[0,\infty)$. We claim that
\[
 G_\alpha(r)-J_*(r)\le-\frac{G_\alpha'(2R(V))}{4R(V)}\bigl(Q(x,y)-r^2\bigr)\qquad(x,y\in E).
\]
For $r\le2R(V)$ the claim follows from $Q(x,y)\ge0$. For $2R(V)<r\le3R(V)$, the first bound on $Q(x,y)$ and monotonicity of $r[-G_\alpha'(r)]$ for $\alpha r<1$ give
\[
 \begin{aligned}
 \frac{r^2-4R(V)^2-Q(x,y)}{r-2R(V)}&\le\frac{8R(V)^2}{r},\\
 \frac{G_\alpha(2R(V))-G_\alpha(r)}{r-2R(V)}&\ge-G_\alpha'(r)
 \ge\frac{2R(V)}{r}[-G_\alpha'(2R(V))].
 \end{aligned}
\]
For $3R(V)\le r\le7.2$, the second bound on $Q(x,y)$ gives
\[
 \frac{r^2-4R(V)^2-Q(x,y)}{r-2R(V)}\le\frac{9R(V)}{4}+\frac{R(V)^2}{2(r-2R(V))}\le\frac{11R(V)}{4}.
\]
Since $e^{-2R(V)t}$ decreases in $t$, we have
\[
 \frac{\int_0^\alpha t^2e^{-2R(V)t}\,dt}{\int_0^\alpha t e^{-2R(V)t}\,dt}
 \le\frac{\int_0^\alpha t^2\,dt}{\int_0^\alpha t\,dt}=\frac{2\alpha}{3}.
\]
From $(1-e^{-u})/u\ge1-u/2$, $r-2R(V)<5.7$ and $\alpha\le0.1522$, we obtain
\[
 \begin{aligned}
 \frac{G_\alpha(2R(V))-G_\alpha(r)}{r-2R(V)}
 &\ge\int_0^\alpha t e^{-2R(V)t}\left(1-\tfrac12(r-2R(V))t\right)\,dt\\
 &\ge[-G_\alpha'(2R(V))]\left(1-\tfrac{\alpha}{3}(r-2R(V))\right)\\
 &>\tfrac{11}{16}[-G_\alpha'(2R(V))].
 \end{aligned}
\]
This proves the claim for $3R(V)\le r\le7.2$.

We apply Riesz rearrangement to $J_*(r)-J_*(2R(V))$, using $J_*(r)=G_\alpha(r)-\frac{G_\alpha'(2R(V))}{4R(V)}r^2$ for pairs in $B[V]$. From $\int_E x\,dx=0$ we obtain
\[
 \iint_{E^2}Q(x,y)\,dx\,dy=2V\int_E\Phi(|x|)\,dx,\qquad
 \iint_{E^2}|x-y|^2\,dx\,dy=2V\int_E|x|^2\,dx.
\]
We integrate the comparison for $G_\alpha$ and apply the Coulomb bound to obtain
\[
 \begin{aligned}
 &D_{G_\alpha}(B[V])-D_{G_\alpha}(E)\\
 &\quad\ge -\frac{VG_\alpha'(2R(V))}{2R(V)}\left[\int_E\bigl(|x|^2-\Phi(|x|)\bigr)\,dx-\int_{B[V]} |x|^2\,dx\right]\\
 &\quad\ge\frac{1-(1+2\alpha R(V))e^{-2\alpha R(V)}}{8}\bigl(D_0(B[V])-D_0(E)\bigr).
 \end{aligned}
\]
The strict Coulomb comparison for $|E\mathbin{\triangle}B[V]|>0$ and the identity $D_\alpha(A)=D_0(A)-D_{G_\alpha}(A)$ for $A=E,B[V]$ give the result.
\end{proof}

\begin{lemma}[Classical minimizers at volumes between $2$ and $2.1$]\label{lem:two-bridge}
For $0\le\alpha\le\alpha_0$ and $2<V\le2.1$, every classical minimizer is a ball.
\end{lemma}
\begin{proof}
Suppose that $E$ minimizes $F_\alpha$ at volume $V$. By Lemma~\ref{lem:diameter-numerics},
\[
 \operatorname{diam}E<7.15<999/139,\qquad
 0\le \frac{P(E)-P(B[V])}{2}<0.859.
\]
We rescale $E$ and $B[V]$ by $(2/V)^{1/3}$ to volume two. At this volume the ball minimizes $F_J(E)$ by the proof of Lemma~\ref{lem:4.2}. On each rescaled set $A$ we have $D_J(A)=D_0(A)-0.139|A|^2$, so scaling back gives
\[
 D_0(B[V])-D_0(E)\le \tfrac V2\big(P(E)-P(B[V])\big).
\]
For $\alpha=0$, we use $H_1(0,2)>0$ and Lemma~\ref{lem:fission-numerics} to obtain
\[
 \begin{aligned}
 F_0(E)-2b_0(V/2)
 &\ge H_1(0,V)-\tfrac12(V-2)\big(P(E)-P(B[V])\big)\\
 &>(0.865-0.859)(V-2)>0,
 \end{aligned}
\]
contrary to comparison with two distant balls.

Suppose $\alpha>0$ and $E$ is nonspherical. For $2\le u\le2.1$ we set
\[
 C_\alpha(u)=\frac{u}{8}\big[1-(1+2\alpha R(u))e^{-2\alpha R(u)}\big].
\]
Since $2\alpha R(u)<1/4$, we have
\[
 0<C_\alpha'(u)=\tfrac18\big[1-(1+2\alpha R(u)-\tfrac43\alpha^2 R(u)^2)e^{-2\alpha R(u)}\big]<\tfrac18 .
\]
By Lemma~\ref{lem:screened-deficit} and the Coulomb bound above,
\[
 F_\alpha(E)-b_\alpha(V)>
 \tfrac12\big(P(E)-P(B[V])\big)\,[2-V+C_\alpha(V)].
\]
By Lemmas~\ref{lem:2.2} and~\ref{lem:fission-numerics}, $V_*(\alpha)<2.0063$. If $V_*(\alpha)\ge2$, the characterization following \eqref{eq:screening-endpoint} gives
\[
 2-V_*(\alpha)+C_\alpha(V_*(\alpha))\ge0.
\]
As $2-u+C_\alpha(u)$ decreases, we obtain a contradiction to ball comparison whenever $2<V\le V_*(\alpha)$.

For $V>\max\{2,V_*(\alpha)\}$, the positivity and monotonicity of $C_\alpha(u)$ give
$2-V+C_\alpha(V)\ge\max\{2,V_*(\alpha)\}-V$.
Since $H_1(\alpha,\max\{2,V_*(\alpha)\})\ge0$, Lemma~\ref{lem:fission-numerics} yields
\[
 H_1(\alpha,V)>0.865\big(V-\max\{2,V_*(\alpha)\}\big).
\]
We conclude that
\[
 F_\alpha(E)-2b_\alpha(V/2)>(0.865-0.859)\big(V-\max\{2,V_*(\alpha)\}\big)>0,
\]
again contrary to comparison with two distant balls. Thus every classical minimizer is a ball.
\end{proof}

\begin{lemma}[Separation at intermediate volumes]\label{lem:midvol-numerical}
Let $T_n(w)=5n^{1/3}+wn^{-2/3}$.
For $n\ge2$ put
\[
 C_{n,h}(R,S)=e^{-h}-\frac{5}{6n}\left(1-\frac{2.178R}{35n^{1/3}}\right)
              -\frac{8}{81S^6}e^{-0.0968R}.
\]
For each $4.2\le W\le14$ there exist $n\in\{2,3,4\}$ and $0<h\le7/16$ such that,
for every $S\ge1$ and $0\le b\le0.121$,
\[
 G\bigl(W(1+h)e^{-h}\bigr)
 - S\bigl[T_n(W)-3S^2+bWR(W) C_{n,h}(R(W),S)\bigr]>0.0002,
\]
where $G$ is given in Lemma~\ref{lem:4.1}.
\end{lemma}
\begin{proof}
We take consecutive endpoints $l,u$ of the partition
$4.2,4.4,5,6,8,11,12.5,14$ with $l\le W\le u$ and choose
\[
 n=\max\{2,\lfloor u/3\rfloor\},\qquad h=u/32 .
\]
The function $C_{n,h}(R,S)$ increases in $R$ and exceeds
$1-7/16-5/12-8/81>0$. Hence
\[
 bWR(W) C_{n,h}(R(W),S)\le 0.121\,u R(u) C_{n,h}(R(u),S).
\]
By concavity, $G(w(1+h)e^{-h})-T_n(w)$ attains its minimum on $[l,u]$ at an endpoint.
We therefore bound the left side of the stated inequality from below by
\[
 \begin{aligned}
 &\min_{w\in\{l,u\}}\big[G(w(1+h)e^{-h})-T_n(w)\big]\\
 &\qquad -(S-1)T_n(u)-0.121\,uR(u)S C_{n,h}(R(u),S)+3S^3 .
 \end{aligned}
\]
The second derivative in $S$ is
$18S+\frac{80}{27}(0.121)uR(u)e^{-0.0968R(u)}S^{-7}\ge18$.
Expanding at $S=1$ and minimizing the resulting quadratic lower bound for $S\ge1$, we obtain
\[
 \begin{aligned}
 &\min_{w\in\{l,u\}}\big[G(w(1+h)e^{-h})-T_n(w)\big]+3-0.121\,uR(u)C_{n,h}(R(u),1)\\
 &\quad-\frac1{36}\left[T_n(u)-9+0.121\,uR(u)
 \left(C_{n,h}(R(u),1)+\frac{16}{27}e^{-0.0968R(u)}\right)\right]_+^2 .
 \end{aligned}
\]
This exceeds $0.00020039$ on $[4.2,4.4]$ and $0.0122705$ on each of the remaining six intervals.
To verify these seven rational comparisons, we use $3.14159265358979<\pi<3.14159265358980$,
bracket roots between successive multiples of $10^{-12}$ by taking powers, and use
\[
 \sum_{j=0}^{13}\frac{(-d)^j}{j!}\le e^{-x}\le\sum_{j=0}^{12}\frac{(-a)^j}{j!}
 \qquad(0\le a\le x\le d\le1/2).
\]
We take lower bounds for both endpoint differences and upper bounds for the two subtracted terms. At $u=4.4$, for example, the resulting lower bound is
\[
 -2.781684098+3-0.2090542752-(0.5711429003)^2/36>0.00020039 .
\]
\end{proof}

\begin{lemma}\label{lem:midvol015}
For $0\le\alpha\le0.121\sqrt[3]{2}$ and $2.1\le V\le7$, $e_\alpha(V)$ is unattained.
\end{lemma}
\begin{proof}
By the dilation in Section~3, it suffices to exclude classical minimizers of $P(\Omega)+\tfrac12 D_b(\Omega)$ for $4.2\le W\le14$ and $0\le b\le0.121$. Suppose $\Omega$ is such a minimizer of volume $W$. By isoperimetry $S(\Omega)\ge1$.
We combine the translation inequality
$|\Omega\mathbin\triangle(\Omega+s\omega)|\le s\int_{\partial\Omega}|\omega\cdot\nu(x)|\,dS(x)$
with the spherical average $\frac{1}{4\pi}\int_{\mathbb S^2}|\omega\cdot\nu(x)|\,d\omega=1/2$ to obtain
\[
 \frac{1}{4\pi}\int_{\mathbb S^2}|\Omega\cap(\Omega+s\omega)|\,d\omega
 \ge (W-s P(\Omega)/4)_+.
\]
Integrating the overlap in polar coordinates and substituting $s=4R(W)t/(3S(\Omega)^2)$ gives
\[
 \begin{aligned}
 \frac1{W^2}\iint_{\Omega^2}e^{-b|x-y|}\,dx\,dy
 &\ge\frac{16}{27S(\Omega)^6}\int_0^1 12t^2(1-t)e^{-4bR(W)t/(3S(\Omega)^2)}\,dt\\
 &\ge\frac{16}{27S(\Omega)^6}e^{-4bR(W)/(5S(\Omega)^2)}
 \ge\frac{16}{27S(\Omega)^6}e^{-0.0968R(W)}.
 \end{aligned}
\]
The middle inequality follows from Jensen's inequality since
$\int_0^1 12t^2(1-t)\,dt=1$ and $\int_0^1 12t^3(1-t)\,dt=3/5$.
For $n$ separated balls of radius $R(W)/n^{1/3}$, the mean pair distance within one ball
is $36R(W)/(35n^{1/3})$. Comparing with these balls and using $(1-e^{-bs})/s\ge b(1-bs/2)$, we obtain
\[
 \frac{5(2P(\Omega)+D_b(\Omega))}{8\pi R(W)^2}
 \le T_n(W)-\frac{5bWR(W)}{6n}\left(1-\frac{2.178R(W)}{35n^{1/3}}\right).
\]
We apply the virial identity, Lemma~\ref{lem:4.1} and the last two bounds to obtain
\[
 \begin{aligned}
 &G\bigl(W(1+h)e^{-h}\bigr)\\
 &\quad\le S(\Omega)\bigg[\frac{5(2P(\Omega)+D_b(\Omega))}{8\pi R(W)^2}-3S(\Omega)^2+bWR(W)e^{-h}\\
 &\hspace{47mm} -\frac{bR(W)}{6W}\iint_{\Omega^2}e^{-b|x-y|}\,dx\,dy\bigg]\\
 &\quad\le S(\Omega)\bigl[T_n(W)-3S(\Omega)^2+bWR(W) C_{n,h}(R(W),S(\Omega))\bigr].
 \end{aligned}
\]
With the choice of $n,h$ from Lemma~\ref{lem:midvol-numerical}, we reach a contradiction.
\end{proof}

\begin{proof}[Proof of Theorem~\ref{thm:1.1}]
By Lemmas~\ref{lem:4.2} and~\ref{lem:two-bridge}, we have spherical rigidity for $V\le2.1$.
Since $2^{-1/3}\alpha_0<2^{-1/3}(0.1522)<0.121$, Lemma~\ref{lem:midvol015} and Proposition~\ref{prop:large14} exclude $V\ge2.1$.
Combining the existence of generalized minimizers with the classification of spherical partitions in Section~2, we obtain Theorem~\ref{thm:1.1}\textup{(i)--(ii)}.
\end{proof}

\section{Local minimality at the stability threshold}\label{sec:stability}

For the Coulomb interaction, Bonacini and Cristoferi~\cite[Theorem~2.9]{BC14} proved that the ball is a strict local minimizer modulo translations for $V<5$ and loses local minimality for $V>5$. Frank~\cite{FrankShapes} constructed a branch of axially symmetric, nonspherical critical points bifurcating from the ball at $V=5$ in our normalization.

For the Yukawa kernel, Pegon's large-volume criterion~\cite[Theorem~C]{Pegon21} gives stability of sufficiently large balls for $\alpha>(2\pi)^{1/3}$ and instability for $0<\alpha<(2\pi)^{1/3}$, as explained in~\cite[Remark~1.7]{r1}. For rapidly decaying repulsive kernels, Goldman, Merlet and Pegon~\cite{GMP} proved global minimality of balls at sufficiently large volumes under a first-moment bound.

Bronsard, DeMason and Topaloglu~\cite[Theorems~1.4 and~1.5]{r1} determined the sharp threshold for nonnegativity of the second variation and characterized local minimality on either side of it. At a finite threshold the second variation vanishes in a mode of degree two. We compute the cubic term along a volume-preserving prolate deformation and show that the ball loses local minimality at the threshold. We also expand the threshold at zero screening.

\begin{proposition}[Local minimality of the ball]\label{prop:stability}
For $0\le\alpha<(2\pi)^{1/3}$, let $V_s(\alpha)$ be the finite stability threshold of Bronsard, DeMason and Topaloglu \cite[Theorem~1.4]{r1}. A ball of volume $V$ is a fixed-volume $L^1$-local minimizer precisely for $0<V<V_s(\alpha)$, with strict minimality modulo translations. At $V=V_s(\alpha)$ arbitrarily small volume-preserving prolate deformations decrease the energy. We have $V_s(0)=5$ and, as $\alpha\downarrow0$,
\begin{equation}\label{eq:5.1}
 V_s(\alpha)=5+\frac{30}{7}\left(\frac{15}{4\pi}\right)^{2/3}\alpha^2+O(\alpha^3).
\end{equation}
For $\alpha\ge(2\pi)^{1/3}$ every ball is a strict fixed-volume $L^1$-local minimizer modulo translations.
\end{proposition}

\begin{proof}
The classification away from a finite threshold follows from \cite[Theorems~1.4 and~1.5]{r1}. To treat the threshold, we deform $B[V]$ by
\[
 A_t=\operatorname{diag}(e^{-t/2},e^{-t/2},e^t),\qquad \det A_t=1.
\]
The normal speed
\[
 \left.\partial_t A_t(R(V)\omega)\right|_{t=0}\cdot\omega
 =\frac{R(V)}{2}(3\omega_3^2-1)
\]
has degree two, the first neutral degree modulo translations \cite[Proposition~5.4 and Appendix~A]{r1}. Thus $[t^2]F_\alpha(A_tB[V])=0$ precisely at $V=V_s(\alpha)$.

By the area formula and axial symmetry,
\[
 \frac{P(A_tB[V])}{P(B[V])}
 =\int_0^1\sqrt{e^t(1-u^2)+e^{-2t}u^2}\,du
 =1+\tfrac25t^2-\tfrac{2}{21}t^3+O(t^4).
\]
Hence $[t^3]\big((1+5t/21)P(A_tB[V])\big)=0$. At $V=V_s(\alpha)$ we obtain
\[
 [t^3]F_\alpha(A_tB[V])=[t^3]\big((1+5t/21)D_\alpha(A_tB[V])\big).
\]

For $x-y=s\omega$, we expand
$|A_t\omega|^2=e^{-t}(1-\omega_3^2)+e^{2t}\omega_3^2$
and use $\frac1{4\pi}\int_{\mathbb S^2}\omega_3^{2j}\,d\omega=(2j+1)^{-1}$ to obtain
\[
 \begin{aligned}
 &\frac{1}{4\pi}\int_{\mathbb S^2}\frac{e^{-\alpha s|A_t\omega|}}{|A_t\omega|}\,d\omega\\
 &\quad=e^{-\alpha s}\bigg[1+\frac{\alpha^2s^2-2\alpha s-2}{10}\,t^2
 +\frac{-2\alpha^3s^3+9\alpha^2s^2-2\alpha s-2}{210}\,t^3\bigg]+O(t^4).
 \end{aligned}
\]
The first four $t$-derivatives of the pair kernel are $O(s^{-1})$ uniformly on $B[V]\times B[V]$ for $t$ near zero. We may therefore integrate the expansion term by term.

For $0\le s\le2R(V)$ the overlap is
\[
 |B[V]\cap(B[V]+s\omega)|=V\left(1-\frac{3s}{4R(V)}+\frac{s^3}{16R(V)^3}\right).
\]
For $\alpha>0$ and $V=V_s(\alpha)$, the change of variables $p=\alpha s$ gives
\[
 \begin{aligned}
 &\frac{105\alpha^2}{4\pi V}[t^3]F_\alpha(A_tB[V])\\
 &\quad=\int_0^{2\alpha R(V)}p\left(1-\frac{3p}{4\alpha R(V)}
       +\frac{p^3}{16(\alpha R(V))^3}\right)
       e^{-p}(-p^3+7p^2-6p-6)\,dp\\
 &\quad=-\frac{54}{(\alpha R(V))^3}
 \left[1-e^{-2\alpha R(V)}\left(\sum_{j=0}^4\frac{(2\alpha R(V))^j}{j!}
             +\frac{(2\alpha R(V))^5}{144}\right)\right]<0 .
 \end{aligned}
\]
The last identity follows by integration by parts, and $1/144<1/5!$ gives the sign.
For $\alpha=0$, the angular expansion and $D_0(B[V])=2VP(B[V])/5$ give
\[
 [t^2]F_0(A_tB[V])=\tfrac25(1-V/5)P(B[V]),\qquad
 [t^3]F_0(A_tB[5])=-\tfrac4{35}P(B[5]).
\]
By stationarity and the sign of the cubic term, for all sufficiently small $t>0$ we have
\[
 F_\alpha(A_tB[V_s(\alpha)])<F_\alpha(B[V_s(\alpha)]).
\]

Finally, the term $-\alpha V^2$ in $D_\alpha(A_tB[V])$ is independent of $t$.
The term of order $\alpha^2$ is
$\tfrac12\alpha^2\iint_{B[V]^2}|A_t(x-y)|\,dx\,dy$. By angular integration and the overlap formula,
\[
 [t^2]\frac1{4\pi}\int_{\mathbb S^2}|A_t\omega|\,d\omega=\tfrac25,\qquad
 \iint_{B[V]^2}|x-y|\,dx\,dy=\tfrac{36}{35}R(V)V^2 .
\]
Since $P(B[V])=3V/R(V)$,
\[
 [t^2]\frac{F_\alpha(A_tB[V])}{P(B[V])}
 =\frac25\left(1-\frac V5\right)
 +\frac{12}{175}V\left(\frac{3V}{4\pi}\right)^{2/3}\alpha^2+O(\alpha^3).
\]
By scaling to the unit ball, we obtain analyticity in $(\alpha,V)$ near $(0,5)$. The $V$-derivative there is $-2/25$. The implicit function theorem and uniqueness of $V_s(\alpha)$ now give \eqref{eq:5.1}.
\end{proof}

\section*{Acknowledgement}
We used AI assistance in developing and checking some of the mathematical arguments.

\end{document}